\documentclass[11pt,letterpaper]{article}
\usepackage[T1]{fontenc}
\usepackage{lmodern}
\usepackage[margin=1.08in]{geometry}
\usepackage{amsmath,amssymb,amsthm}
\usepackage{xcolor}
\definecolor{artifactblue}{RGB}{21,72,138}
\usepackage[hidelinks,pdftitle={Primes Between Consecutive Cubes in Lean},pdfauthor={Dian Chen}]{hyperref}
\usepackage[expansion=false]{microtype}
\newtheorem{theorem}{Theorem}
\newcommand{\artifactlean}{https://github.com/okcd00/primes-between-cubes/tree/642830bf082e5e6862e79a1b82ee1cd9e8d256e7/research/cryptids/distributed/schoenfeld-435}

\newcommand{\artifactbundle}{https://github.com/okcd00/primes-between-cubes/releases/download/v2/primes-between-cubes-v2-release.tar.gz}
\newcommand{\artifactsource}{https://github.com/okcd00/primes-between-cubes/releases/download/v2/primes-between-cubes-v2-source.tar.gz}
\newcommand{\artifactshortlink}[2]{\href{#1}{\textcolor{artifactblue}{\underline{\texttt{github.com/\ldots/#2}}}}}
\title{Primes Between Consecutive Cubes in Lean}
\author{Dian Chen\\[3pt]\small\href{mailto:joshua.cd@alibaba-inc.com}{\texttt{joshua.cd@alibaba-inc.com}}}
\date{}
\begin{document}
\maketitle
\begin{abstract}
We formalize in Lean~4 the assertion that between the cubes of any two
consecutive positive integers there is a prime. For integers \(n\ge511\),
an explicit bound of Schoenfeld for Chebyshev's function yields a prime
in \((n^3,(n+1)^3)\); below this threshold, the Lean kernel checks a finite
family of Pratt certificates. The final declarations do not assume the
Riemann hypothesis: the imported Schoenfeld bound is derived from a pinned
Lean formalization of that hypothesis. A separate check with con-leche
compares the exported proof with an independently built specification.
The contribution is the formalization and its verification artifacts,
rather than a new prime-gap theorem.
\end{abstract}

\section{Introduction}
Caldwell and Cheng established the existence of a prime between consecutive
positive integer cubes under the Riemann hypothesis \cite[Lemma~5]{caldwell}.
We give a direct formalization of this result. The analytic step uses the
bound for Chebyshev's function \(\psi\), and the finite step uses explicit
primality certificates.

\begin{theorem}\label{thm:cubes}
For every integer \(n\ge1\), there is a prime \(p\) such that
\[
  n^3<p<(n+1)^3.
\]
\end{theorem}

Sections~\ref{sec:analytic} and~\ref{sec:finite} describe the two parts of
the proof. Section~\ref{sec:verification} distinguishes the native Lean
build from the independent check of its export.

\paragraph{Code and data availability.}
The \href{\artifactlean}{Lean source} is pinned to the release commit.
The source and reproducibility archives are available at
\url{https://github.com/okcd00/primes-between-cubes/releases/tag/v2}.
See Section~\ref{sec:repro} for direct downloads and replay instructions.

\section{The analytic argument}\label{sec:analytic}
Let \(\psi\) and \(\theta\) denote the Chebyshev functions, as defined in
Mathlib. The imported form of Schoenfeld's bound
\cite[Theorem~10]{schoenfeld} gives
\[
  |\psi(x)-x|<\frac{\sqrt{x}(\log x)^2}{8\pi}\qquad(x\ge 366/5).
\]
We also use \(\theta(x)\le\psi(x)\) and
\(\psi(x)-\theta(x)\le2\sqrt{x}\log x\) for \(x\ge1\) in the endpoint
estimates. Put \(m=n+1\), \(a=(m-1)^3\), and \(b=m^3\). If \(m\ge512\), both
endpoints exceed \(366/5\). The error bound at \(a\) is at most that at
\(b\), since the factors in the bound are nonnegative and increasing
on this range.
With \(\pi\ge3\) and \(\log b=3\log m\), we obtain
\[
 \theta(b)-\theta(a)>
  b-a-\sqrt b\left(\tfrac34(\log m)^2+6\log m\right).
\]
Here only the upper endpoint needs the bound on \(\psi-\theta\).

For the numerical bound, let \(t=(m/512)^{1/4}\ge1\).
The first four terms of the exponential series at \(7/10\) sum to
\(12013/6000>2\), so \(\log 512\le 63/10\). Using
\(\log t\le t-1\) gives
\(\log m\le 63/10+4(t-1)\le(63/10)t\).
Consequently
\[
 \tfrac34(\log m)^2+6\log m
   \le \tfrac{27027}{400}t^2
   <\tfrac{299}{100}\sqrt m,
\]
where \(\sqrt{512}\ge181/8\) and
\((299/100)(181/8)-27027/400=13/160>0\).
Multiplying by \(\sqrt b=m\sqrt m\) gives an error strictly less than
\((299/100)m^2\). Since \(3m\le(3/512)m^2\) and \(3/512<1/100\),
\(b-a=3m^2-3m+1\ge(299/100)m^2\). Thus \(\theta(b)>\theta(a)\).
Since \(\theta(b)>\theta(a)\), the interval \((a,b]\) contains a
prime. The integer \(b=m^3\) is composite, so this prime lies strictly
between \(a\) and \(b\).

\section{Finite certificates and formal statement}\label{sec:finite}
The finite development supplies certificates for \(1\le n\le512\),
in two groups of 256 intervals. Each group combines four batches
whose checks evaluate with \texttt{decide +kernel}. The proof of Theorem~\ref{thm:cubes} uses
the finite prefix for \(n<511\) and the analytic estimate for \(n\ge511\);
the finite certificates at \(n=511,512\) overlap the analytic range.

The adapter specializes the analytic argument to the Mathlib Chebyshev
functions. The native file \texttt{SchoenfeldCubeNative.lean} imports
\texttt{BoundSolution} from the pinned upstream build and supplies its
\texttt{schoenfeld\_strict\_bound} to the adapter. The two checked declarations are
\texttt{CubePrime.primeBetweenCubes} and
\texttt{CubePrime.primeStrictlyBetweenConsecutiveCubes}. The former
uses a named predicate; the latter writes the same strict existential
statement explicitly. Neither takes RH as a hypothesis.

\section{Verification record}\label{sec:verification}
The \href{\artifactlean}{pinned source and replay instructions}
use Lean 4.35.0, Mathlib \texttt{56a00585}, the compact RH source
\texttt{72fead10}, and the Schoenfeld formalization \texttt{0e52d7b1}.
The compact provider \cite{sernau} was checked independently at Waterloo
\cite{waterloo}; MIT separately verified the Schoenfeld composition
\cite{sutherland}. Neither report covers the cube-specific replay.
In the \href{https://github.com/okcd00/primes-between-cubes/blob/0088d0654c62f0aef2fc59b3290aaad78c77b8a2/V2-RUN-REPORT.md}{native and independent run receipt},
the native build and its wrapper exited zero. The terminal receipt is
2026-12-01 at 19:35 UTC (2026-12-02 at 03:35 UTC+08). The native audits of the RH statement,
the Schoenfeld bound and the two cube statements reported only
\texttt{propext}, \texttt{Classical.choice} and \texttt{Quot.sound}.
The separately built exact challenge matched its pinned export digest.
The export of the native build and the separate con-leche comparison
both completed with exit status zero. In verified mode, con-leche checked
that same export against the two exact statements in the isolated
specification (206,394 candidate declarations and 385 challenge
declarations). The wrapper also audited the exported declarations. The
two checked statements express the same theorem; neither check is a
second verification of the upstream Schoenfeld development.

An earlier verification route attempted to link the cube theorem
directly to the original Lean 4.33.1 RH development. The release
instead uses the compact Lean 4.35.0 development through the
Schoenfeld bound. The successful checks reported here are for the
latter route only.

\section{Relation to prior work}
Beyond the conditional result of Caldwell and Cheng, Diouf gave a
separate argument for the full-range result
\cite[Section~3]{diouf}; the equality used in the passage from (29) to (30)
is not justified by the preceding argument. Johnston et al.~\cite{johnston}
give a large finite-range prime result and an all-range almost-prime result.

O'Neill et al.~\cite[Theorem~1]{oneill} give prime existence between consecutive
integer \(11/5\) powers. This implies the cube theorem: for \(n\ge3\) the
increase of \(x^{15/11}\) on \([n,n+1]\) exceeds 2, so the interval contains
consecutive integer bases whose \(11/5\) powers fit between the cubes. The
primes \(2\) and \(11\) handle \(n=1,2\). Their Appendix~H describes a
Lean development that takes RH, cited results and finite computations
as hypotheses.

Koch \cite{koch} gives a stronger count of at least \(\max\{4,2n+1\}\)
primes, applying Schoenfeld's bound for \(\theta\) for \(n\ge15\) and
checking the first fourteen intervals by exact arithmetic. That work
does not provide a Lean formalization.

The \texttt{cramer-rh} development \cite{cramer} imports a formal RH proof
and supplies a Lean version, without an RH premise, of the closed-interval
theorem of Carneiro, Milinovich and Soundararajan \cite[Theorem~5]{cms}.
That theorem implies the cube statement: at \(x=n^3\), \(n\ge2\), its
interval length \((22/25)\sqrt{x}\log x\) is at most
\((66/25)n^2<(n+1)^3-n^3\), since \(\log n\le\sqrt n\). The lower endpoint
is composite, and \(p=2\) handles \(n=1\). The cube-specific formalization
here uses a separate, direct Schoenfeld-\(\psi\) route.

\section{Reproducing the verification}\label{sec:repro}
\noindent\textbf{Source archive} (Lean modules, certificates, specification, and build scripts):\\
\artifactshortlink{\artifactsource}{primes-between-cubes-v2-source.tar.gz}

\smallskip
\noindent\textbf{Reproducibility bundle} (instructions, challenge, bootstrap, manifest, and receipt):\\
\artifactshortlink{\artifactbundle}{primes-between-cubes-v2-release.tar.gz}

\smallskip
The release page listed on page~1 provides \texttt{SHA256SUMS-v2}.
Neither archive includes the reference candidate
export or mirrors the external dependencies; the build retrieves the
pinned inputs and generates the export. The build and checker are
separate phases:
\begin{enumerate}
\item Build the MIT Schoenfeld example at the recorded source pins.
Compile the nine cube modules using the same Lean and Mathlib, taking the
bound from the upstream solution. Record the final native object's digest
and the four axiom audits.
\item In a separate build directory, export the exact challenge using
only Mathlib as a proof dependency. Export the candidate from the audited
native object. Check the challenge against its pinned digest.
\item With con-leche at \texttt{5dc36dc1}, run verified comparison of
the two statements. Require both target justifications and exit zero.
Match the checker input digest to the digest recorded when exporting the
native result. Existing authenticated exports can be compared without
building the upstream proof again.
\end{enumerate}
The reference candidate export is 5,209,477,993 bytes; the isolated
challenge is 793,592 bytes. Their reference SHA-256 digests are:
\begin{quote}\small
Candidate: \texttt{735e5e714a835a0b05288f13dc6166cb03a8d66f32d538b8dbb955a6328c3cfe}
\par\smallskip
Challenge: \texttt{75a70364fb0d9026f3220cf0ebae361cefb2df217f82a0cbd3279407d6728968}
\end{quote}
These digests identify the reference bytes; they do not replace proof
checking. The bundled driver was tested for package integrity and
preflight checks. The end-to-end verification evidence is the recorded
reference run; package checks do not constitute a separate proof replay.
\paragraph{Acknowledgment.}
The finite checker adapts elementary Lean lemmas from Steve Hubbard's
GoldbachLean implementation of Pratt certificates. The source preserves
the attribution and Apache 2.0 notice.

\paragraph{Use of generative AI.}
OpenAI Dot assisted with proof development, Lean implementation,
assembly of the replay package, literature checking, and manuscript
preparation. The verification claims above refer to the recorded Lean
and con-leche runs.

\end{document}